\documentclass[11pt,a4paper]{article}

\usepackage[a4paper,margin=30mm]{geometry}
\usepackage[T1]{fontenc}
\usepackage{lmodern}
\usepackage{microtype}

\usepackage[reqno]{amsmath}
\usepackage{amssymb,amsthm,mathtools,comment}
\usepackage{aliascnt}

\usepackage{enumitem}
\usepackage[numbers,sort&compress]{natbib}
\usepackage{tikz}
\usetikzlibrary{arrows.meta}
\usepackage[colorlinks=true,linkcolor=blue,citecolor=red,urlcolor=blue]{hyperref}
\usepackage[noabbrev]{cleveref}
\makeatletter
\renewcommand{\section}{\@startsection{section}{1}\z@
  {2.5ex\@plus 1ex\@minus .2ex}{1.2ex\@plus .2ex}
  {\normalfont\large\bfseries\centering}}
\renewcommand{\subsection}{\@startsection{subsection}{2}\z@
  {2ex\@plus .8ex\@minus .2ex}{.8ex\@plus .2ex}
  {\normalfont\normalsize\bfseries\raggedright}}
\makeatother

\renewenvironment{abstract}{%
  \par\medskip
  {\centering\normalfont\normalsize\bfseries Abstract\par}%
  \vspace{0.6em}%
  \begingroup
  \normalfont\normalsize
  \leftskip=3pc\relax
  \rightskip=3pc\relax
  \parindent=1.5em\relax
  \indent\ignorespaces
}{%
  \par\endgroup\medskip
}

\newtheorem{theorem}{Theorem}[section]

\newaliascnt{lemma}{theorem}
\newtheorem{lemma}[lemma]{Lemma}
\aliascntresetthe{lemma}
\newaliascnt{proposition}{theorem}
\newtheorem{proposition}[proposition]{Proposition}
\aliascntresetthe{proposition}
\newaliascnt{corollary}{theorem}

\aliascntresetthe{corollary}
\newaliascnt{claim}{theorem}
\newtheorem{claim}[claim]{Claim}
\aliascntresetthe{claim}
\newaliascnt{conjecture}{theorem}
\newtheorem{conjecture}[conjecture]{Conjecture}
\aliascntresetthe{conjecture}
\newaliascnt{definition}{theorem}

\aliascntresetthe{definition}
\newaliascnt{fact}{theorem}

\aliascntresetthe{fact}
\theoremstyle{remark}
\newaliascnt{remark}{theorem}

\aliascntresetthe{remark}
\newenvironment{claimproof}[1][Proof]{%
  \begin{proof}[#1]%
}{\end{proof}}

\DeclareMathOperator{\dist}{dist}
\crefname{theorem}{Theorem}{Theorems}
\crefname{lemma}{Lemma}{Lemmas}
\crefname{claim}{Claim}{Claims}
\crefname{section}{Section}{Sections}
\crefname{corollary}{Corollary}{Corollaries}
\crefname{proposition}{Proposition}{Propositions}
\crefname{conjecture}{Conjecture}{Conjectures}
\crefname{fact}{Fact}{Facts}
\crefname{equation}{Equation}{Equations}
\crefname{definition}{Definition}{Definitions}
\crefname{remark}{Remark}{Remarks}

\allowdisplaybreaks

\title{Cycle Factors in Large Strongly $k$-Connected Tournaments}
\author{
Yangyang Cheng\thanks{
Faculty of Computer Science and Mathematics,
University of Passau, Passau, Germany.
Partially supported by the Deutsche Forschungsgemeinschaft
(DFG, German Research Foundation)-542321564.
Corresponding author. Email:
\texttt{yangyang.cheng@uni-passau.de}.
}
\and
Zhilan Wang\thanks{
School of Mathematics, Shandong University,
Jinan, Shandong 250100, China.
Supported by the Shandong Seed Program
(No. SDZZ-ZR-202602189).
Email: \texttt{zhilanwang@sdu.edu.cn}.
}
}
\date{}

\begin{document}
\maketitle

\begin{abstract}
We prove that for each fixed $k\ge1$, every sufficiently large strongly
$k$-connected tournament of order $n$ has a cycle factor with any
prescribed cycle lengths $n_1,\ldots,n_k\ge3$ summing to $n$. This
confirms a conjecture of Song [J. Combin. Theory
Ser. B 57 (1993), 18--25]. We also show that strong
$(k+10s)$-connectivity suffices if $s$ distinct vertices are prescribed
on $s$ different cycles, where $0\le s\le k$. In particular, when every cycle is required to contain a prescribed vertex, our result improves the connectivity bound of Kang and Kim from $10^{50}k$ to $11k$ for sufficiently large tournaments.

\smallskip

\noindent\textbf{Keywords.}
Tournaments; cycle factors; strong connectivity.

\noindent\textbf{Mathematics Subject Classification.}
05C20, 05C38, 05C40, 05C70.
\end{abstract}

\section{Introduction}

The study of cycles in tournaments has a long and rich
history.
In 1959, Camion~\cite{Camion} proved that every strongly
connected tournament contains a Hamilton cycle.
This was subsequently strengthened by Moon~\cite{Moon},
who showed that every strongly connected tournament is
vertex-pancyclic, that is, every vertex lies on a cycle
of every possible length. 
For more results on cycles in tournaments, we refer the reader to
\cite{GKLV2023,KuhnLapinskasOsthusPatel,KO2013,Thomassen1980}. A natural extension of these results is to ask whether
strong connectivity guarantees a cycle factors.

A \emph{$k$-cycle factor} of a tournament $T$ is a collection of
$k$ vertex-disjoint cycles covering $V(T)$.
As a generalization of Camion's theorem, Bollob\'as
\cite{Reid1989} asked for the least integer $g(k)$ such that
every sufficiently large strongly $g(k)$-connected tournament contains a $k$-cycle factor.
Reid~\cite{Reid} established that $g(2)=2$ by proving that
every strongly $2$-connected tournament on $n\ge6$ vertices,
with the exception of the Paley tournament on seven vertices,
contains two vertex-disjoint cycles of lengths $3$ and $n-3$.
Chen, Gould and Li~\cite{ChenGouldLi} subsequently resolved the problem
of Bollob\'as by proving that every strongly $k$-connected
tournament on at least $8k$ vertices contains a $k$-cycle
factor, thereby establishing that $g(k)=k$.

A more general problem is to prescribe the lengths of the
cycles in a $k$-cycle factor.
We say that an $n$-vertex tournament admits \emph{arbitrary
$k$-cycle factors} if, for integers
$n_1\ge\ldots\ge n_k\ge3$ with $\sum_{i=1}^{k}n_i=n$,
it contains $k$ vertex-disjoint cycles of lengths
$n_1,\ldots,n_k$, respectively.
Let $f(k)$ be the least integer such that every sufficiently
large strongly $f(k)$-connected tournament admits arbitrary
$k$-cycle factors.
Clearly, $f(k)\ge g(k)$.
Song~\cite{Song} strengthened Reid's result by showing that
$f(2)=2$ and conjectured that $f(k)=g(k)$ for every positive
integer $k$.
In view of the result of Chen, Gould and Li,
Song's conjecture can be stated as follows.

\begin{conjecture}[Song~\cite{Song}]\label{conj:song}
For every positive integer $k$, there exists an integer
$n_0=n_0(k)$ such that every strongly $k$-connected
tournament on $n\ge n_0$ vertices admits arbitrary
$k$-cycle factors.
\end{conjecture}

For $k\ge3$, even the existence of $f(k)$ remained open
until K\"uhn, Osthus and Townsend~\cite{KuhnOsthusTownsend} established that
$f(k)\le10^{10}k^4\log k$.
They further asked whether a linear bound on $f(k)$ could
be obtained.
Kang and Kim~\cite{KangKim} answered this question affirmatively.
In fact, they proved the following stronger result, which
allows each cycle in the factor to contain a prescribed vertex.

\begin{theorem}[Kang--Kim~\cite{KangKim}]\label{thm:KK}
Let $k$ be a positive integer and let $T$ be a strongly
$10^{50}k$-connected tournament on $n$ vertices.
Then for any integers $n_1,\ldots,n_k\ge3$ with
$\sum_{i=1}^k n_i=n$ and any distinct vertices
$v_1,\ldots,v_k\in V(T)$, there is a cycle factor
$C_1,\ldots,C_k$ of $T$ such that $C_i$ has length $n_i$
and $v_i\in V(C_i)$ for all $1\le i\le k$.
\end{theorem}

Thus, the order of magnitude of $f(k)$ was determined,
but its exact value remained unknown for general $k$.
In this paper, we resolve the \cref{conj:song} by proving
the following theorem.

\begin{theorem}\label{thm:main}
For every positive integer $k$, there exists an integer
$n_0=n_0(k)$ such that every strongly $k$-connected tournament
on $n\ge n_0$ vertices admits arbitrary $k$-cycle factors.
\end{theorem}

Moreover, we prove a common generalization of
\cref{thm:main,thm:KK} for large tournaments.
We show that if $s$ of the $k$ cycles are required to contain
prescribed vertices, then an additional connectivity of $10s$
suffices.

\begin{theorem}\label{thm:prescribed-vertices}
For every positive integer $k$, there exists an integer
$n_0=n_0(k)$ such that the following holds.
Let $s$ be an integer with $0\le s\le k$, and let $T$ be a
strongly $(k+10s)$-connected tournament on $n\ge n_0$ vertices.
Then for any integers $n_1,\ldots,n_k\ge3$ with
$\sum_{i=1}^k n_i=n$ and any distinct vertices
$v_1,\ldots,v_s\in V(T)$, there is a cycle factor
$C_1,\ldots,C_k$ of $T$ such that $C_i$ has length $n_i$
for all $1\le i\le k$ and $v_i\in V(C_i)$ for all
$1\le i\le s$.
\end{theorem}

Note that \cref{thm:prescribed-vertices} reduces to \cref{thm:main} when $s=0$. Taking $s=k$ in \cref{thm:prescribed-vertices}, we improve
the connectivity bound of Kang and Kim~\cite{KangKim} from $10^{50}k$ to $11k$ for sufficiently large tournaments. Although their constants were not optimized, their approach in its present form cannot yield a bound below $10^9k$.\footnote{This observation was verified with the assistance of GPT, based on their construction of $k$ vertex-disjoint strongly $10^9$-connected subtournaments.} Thus, our result goes beyond a mere optimization of constants.

\paragraph{Organization.}
The remainder of the paper is organized as follows.
In Section~2, we introduce the notation and collect several auxiliary results on tournaments, connectivity, and directed paths.
In Section~3, we prove our main results. We first establish the existence of arbitrary cycle factors in the cases of large and bounded separators, and then use these results to prove Theorems~1.3 and~1.4.

\section{Notation and auxiliary results}\label{sec:preliminaries}

\subsection{Notation}

All digraphs are finite and loopless, with at most one edge in each direction between any two vertices, and all paths and cycles are directed. For a positive integer $k$, write $[k]=\{1,\ldots,k\}$. For a digraph $G$, we write $V(G)$ and $E(G)$ for its vertex set and edge set, respectively, and $|G|=|V(G)|$ for its order. For
$U\subseteq V(G)$, let $G[U]$ denote the subdigraph induced by $U$ and write $G-U=G[V(G)\setminus U]$. We write $xy$ for the edge directed from $x$ to $y$. For disjoint sets $A,B\subseteq V(G)$, write $A\to B$ if $ab\in E(G)$ for all $a\in A$ and $b\in B$, and say that $A$ \emph{dominates} $B$. We also write $x\to B$ for
$\{x\}\to B$, $A\to y$ for $A\to\{y\}$, and $x\to y$ for $xy\in E(G)$.

For $v\in V(G)$, let $N_G^-(v)$ and $N_G^+(v)$ denote the sets of its \emph{in-neighbours} and \emph{out-neighbours} in $G$, called its \emph{in-neighbourhood} and \emph{out-neighbourhood}, respectively, and let $d_G^-(v)=|N_G^-(v)|$ and $d_G^+(v)=|N_G^+(v)|$ be its \emph{in-degree} and \emph{out-degree}. For $U\subseteq V(G)$, write $N_G^\pm(U)=(\bigcup_{v\in U}N_G^\pm(v))\setminus U$ and $N_G^\pm[U]=U\cup N_G^\pm(U)$. The \emph{semidegree} of $v$ is $d_G^0(v)=\min\{d_G^-(v),d_G^+(v)\}$, and the \emph{minimum semidegree} of $G$ is $\delta^0(G)=\min_{v\in V(G)}d_G^0(v)$. A vertex outside a set $X\subseteq V(G)$ is \emph{mixed} on $X$ if it
has both an in-neighbour and an out-neighbour in $X$.

An \emph{$(x,y)$-path} is a path with initial vertex $x$ and terminal vertex $y$, which are called its \emph{endvertices}. All other vertices of the path are its \emph{internal vertices}. More generally, for sets $X,Y\subseteq V(G)$, an \emph{$(X,Y)$-path} is a path with initial vertex in $X$ and terminal vertex in $Y$, and we write $(x,Y)$-path or $(X,y)$-path when $X=\{x\}$ or $Y=\{y\}$. Two distinct paths are \emph{internally disjoint} if they have no common vertices other than their endvertices. The \emph{length} of a path
or cycle is its number of edges, so a path $P$ has length $|P|-1$ and a cycle $C$ has length $|C|$. Let $\dist_G(x,y)$ denote the minimum length of an $(x,y)$-path in $G$. An $(x,y)$-path of length $\dist_G(x,y)$ is called a \emph{shortest} $(x,y)$-path.

A digraph $G$ is \emph{strongly connected} if it contains an $(x,y)$-path for all distinct $x,y\in V(G)$. A \emph{strong component} of $G$ is a maximal strongly connected subdigraph of $G$, and the vertex sets of the strong components partition $V(G)$. A strong component is \emph{initial} if it receives no edge from any other strong component, and \emph{terminal} if it sends no edge to any other strong component. If $G$ is a tournament, its strong components can be uniquely ordered as $G_1,\ldots,G_t$ such that $V(G_i)\to V(G_j)$ for all $1\le i<j\le t$. In particular, $G_1$ and $G_t$ are the unique initial and terminal strong components of
$G$, respectively.

A digraph $G$ is \emph{strongly $k$-connected} if $|G|>k$ and $G-S$ is strongly connected for every $S\subseteq V(G)$ with $|S|<k$. Note that $\delta^0(G)\ge k$ in this case. In a tournament $T$, a set $S\subseteq V(T)$ is a \emph{separator} if $|T-S|\ge2$ and $T-S$ is not strongly connected, and is \emph{minimal} if no proper subset of $S$ is a separator of $T$.

We use standard hierarchy notation for constants. For positive real numbers $a$ and $b$, we write $a\ll b$ to mean that there exists a non-decreasing function $f\colon(0,\infty)\to(0,\infty)$ such that the subsequent assertions hold whenever $a\le f(b)$. Hierarchies with more constants are defined analogously from right to left, and $a\ll b,c$ means $a\ll\min\{b,c\}$.

\subsection{Preliminary results}

\begin{proposition}[R\'edei \cite{Redei}]\label{re}
Every tournament has a Hamilton path.
\end{proposition}

\begin{proposition}[Moon \cite{Moon}]\label{mo}
Every strongly connected tournament of order $n\ge3$ contains a
cycle of every length from $3$ to $n$.
\end{proposition}

We next present three basic propositions on tournaments.

\begin{proposition}\label{degree}
Let $T$ be a tournament and let $d\ge0$ be an integer. Then at most
$2d+1$ vertices of $T$ have out-degree at most $d$, and at most
$2d+1$ vertices of $T$ have in-degree at most $d$.
\end{proposition}

\begin{proof}
Let $X=\{v\in V(T):d_T^+(v)\le d\}$. Since
$\binom{|X|}{2}=\sum_{v\in X}d_{T[X]}^+(v)\le d|X|$, we have
$|X|\le2d+1$. The assertion for in-degrees follows similarly.
\end{proof}

\begin{proposition}\label{prop:separator}
Let $S$ be a minimal separator of a tournament $T$ and let
$V(T)=X\cup S\cup Y$ be a partition with $X,Y\ne\emptyset$ and
$X\to Y$. Then every vertex of $S$ has an out-neighbour in $X$ and
an in-neighbour in $Y$.
\end{proposition}

\begin{proof}
Otherwise, there exists a vertex $v\in S$ such that
$X\to Y\cup\{v\}$ or $X\cup\{v\}\to Y$. Thus $S\setminus\{v\}$ is a
separator of $T$, contradicting the minimality of $S$.
\end{proof}

\begin{proposition}\label{prop:connectivity}
Let $T$ be a tournament, let $r\ge1$ be an integer, and let
$U\subseteq V(T)$ with $|T-U|>r$. If $|S\setminus U|\ge r$ for
every minimal separator $S$ of $T$, then $T-U'$ is strongly
$r$-connected for every $U'\subseteq U$.
\end{proposition}

\begin{proof}
Let $U'\subseteq U$. Then $|T-U'|\ge|T-U|>r$. For every separator
$S'$ of $T-U'$, the set $S'\cup U'$ is a separator of $T$, so it
contains a minimal separator $S$ of $T$. Since $U'\subseteq U$, we
have $|S'|\ge|S\setminus U|\ge r$, as required.
\end{proof}

An ordering $v_1,\ldots,v_m$ of the vertices of a tournament $T$ is
a \emph{median order} if it maximizes the number of forward edges,
namely edges $v_iv_j\in E(T)$ with $i<j$. The following is an
immediate consequence of the feedback property of median orders.

\begin{proposition}[Havet--Thomass\'e \cite{HavetThomasse}]
\label{med}
Let $v_1,\ldots,v_m$ be a median order of a tournament $T$ of order
$m$. Then $v_1\cdots v_m$ is a Hamilton path of $T$, and
$d_T^-(v_1),d_T^+(v_m)\le\lfloor(m-1)/2\rfloor$.
\end{proposition}

\begin{proposition}[Menger \cite{Menger}]\label{menger}
Let $G$ be a digraph and let $x,y$ be two distinct vertices of $G$
with $xy\notin E(G)$. Then the maximum number of pairwise internally
disjoint $(x,y)$-paths in $G$ equals the minimum size of a set
$S\subseteq V(G)\setminus\{x,y\}$ such that $G-S$ contains no
$(x,y)$-path.
\end{proposition}

A set $C\subseteq V(G)$ is called a \emph{vertex cover} of a graph
$G$ if every edge of $G$ has at least one endvertex in $C$. For two
disjoint vertex sets $X$ and $Y$ in a digraph, a \emph{matching}
from $X$ to $Y$ is a set of pairwise vertex-disjoint edges directed
from $X$ to $Y$.

\begin{proposition}[K\H{o}nig \cite{ko}]\label{ko}
In every bipartite graph, the maximum size of a matching equals the
minimum size of a vertex cover.
\end{proposition}

The classical Gy\H{o}ri--Lov\'asz theorem~\cite{Gyori,Lovasz} states
that for any $k$-connected graph $G$ on $n$ vertices, any distinct
vertices $z_1,\ldots,z_k\in V(G)$, and any positive integers
$n_1,\ldots,n_k$ with $\sum_{i=1}^k n_i=n$, there is a vertex
partition $V(G)=V_1\cup\cdots\cup V_k$ such that $z_i\in V_i$,
$|V_i|=n_i$, and $G[V_i]$ is connected for each $i\in[k]$.
Lov\'asz~\cite{Lovasz} also established a directed version of this
theorem. We use the version under local connectivity given by
Hajiaghayi et al.~\cite[Appendix A]{HJKM}.

Let $G$ be a digraph and let $R\subseteq V(G)$ be a set of vertices
of in-degree zero. For a nonempty subset $R'\subseteq R$, a vertex
$v\in V(G)\setminus R$ is \emph{locally connected} to $R'$ if either
$v\in N_G^+(R')$, or $G$ contains $|R'|$ pairwise internally
disjoint $(R',v)$-paths whose initial vertices need not be distinct.
Let $L_{R'}$ denote the set of all vertices in $V(G)\setminus R$
that are locally connected to $R'$.

\begin{lemma}[Hajiaghayi et al.~\cite{HJKM}]
\label{thm:local-partition}
Let $G$ be a digraph and let $R=\{v_1,\ldots,v_k\}$ be a set of
vertices of in-degree zero in $G$. Let $c_1,\ldots,c_k$ be positive
integers with $\sum_{i=1}^k c_i=|G|-k$. If
$|L_{R'}|\ge\sum_{v_i\in R'}c_i$ for every nonempty
$R'\subseteq R$, then $G$ admits a vertex partition
$V(G)=V_1\cup\cdots\cup V_k$ such that for each $i\in[k]$,
$v_i\in V_i$, $|V_i|=c_i+1$, and for every $u\in V_i\setminus\{v_i\}$,
there exists a $(v_i,u)$-path in $G[V_i]$.
\end{lemma}

\subsection{Nonseparating sets and paths}\label{subsec:nonseparating-tools}

The next lemma provides a set from which vertices can be deleted without reducing the strong connectivity by more than one.

\begin{lemma}\label{lem:prescribed-selection}
For every integer $k\ge2$ and constants $\gamma,c>0$,
there exist a constant $\alpha=\alpha(k,\gamma)>0$
and an integer $n_0$ such that the following holds.
Let $T$ be a strongly $k$-connected tournament on
$n\ge n_0$ vertices and let $\mathcal W=\{W_1,\ldots,W_t\}$
be a family of vertex sets of $T$ with $t\le n^c$ and $|W_i|\ge\gamma n$ for each $i\in[t]$.
Then there exists a set $U\subseteq V(T)$ with
$|U|\le n/2$ and $|U\cap W_i|\ge\alpha n$ for each
$i\in[t]$, such that $|S\setminus U|\ge k-1$
for every minimal separator $S$ of $T$.
\end{lemma}

\begin{proof}
Let
$1/n_0\ll\alpha\ll p\ll\gamma\ll 1$ and $1/n_0\ll1/c$.
Let $S$ be a minimal separator of $T$ of size $s$.
Then there is a partition $V(T)=X\cup S\cup Y$ with
$X,Y\ne\emptyset$ and $X\to Y$.
Since $d_T^+(v)\ge |Y|$ for every $v\in X$ and
$d_T^+(v)\le |Y|+s-1$ for every $v\in Y$,
outside $S$, vertices of out-degree less than $|Y|$
belong to $Y$, and those of out-degree at least
$|Y|+s$ belong to $X$.
Let $Z=\{v\in V(T):|Y|\le d_T^+(v)\le |Y|+s-1\}$.
Note that $d^+_{T[X]}(v)\le s-1$ for every $v\in Z\cap X$
and $d^-_{T[Y]}(v)\le s-1$ for every $v\in Z\cap Y$.
By \cref{degree}, $|Z\cap X|,|Z\cap Y|\le2s-1$.
Consequently, $|Z|\le |Z\cap X|+|Z\cap Y|+|Z\cap S|<5s$.

Fix the value of $|Y|$.
Consider all partitions $V(T)=A\cup B$ such that every
vertex of out-degree less than $|Y|$ belongs to $B$,
every vertex of out-degree at least $|Y|+s$ belongs to $A$,
and the remaining vertices are assigned arbitrarily.
Since $|Z|<5s$, there are at most $2^{5s}$ such partitions.

For each such partition $(A,B)$, construct an auxiliary
bipartite graph $H$ with bipartition $(A,B)$ by joining
$a\in A$ and $b\in B$ if and only if $ba\in E(T)$.
By the degree bounds above, there is such a partition
with $X\subseteq A$ and $Y\subseteq B$.
Since $X\to Y$, every edge of $H$ has at least one end
in $S$. Thus $S$ is a vertex cover of $H$.
Moreover, $S$ is minimal, since otherwise a proper subset
$S'\subseteq S$ covering all edges of $H$ would satisfy
$A\setminus S'\to B\setminus S'$.
As $X\subseteq A\setminus S'$ and $Y\subseteq B\setminus S'$,
this contradicts the assumption that $S$ is a minimal
separator of $T$.

By branching on the two ends of an uncovered edge,
we see that $H$ has at most $2^s$ minimal vertex covers
of size $s$. Since $|Y|$ takes at most $n$ distinct values,
the number of minimal separators of $T$ of size $s$
is at most $n\cdot2^{5s}\cdot2^s=n64^s$.

Select each vertex independently with probability $p$
to form $U_0$. Call a minimal separator $S$ bad if
$|S\cap U_0|\ge |S|-k+2$.
By the union bound, for every minimal separator $S$
of size $s$, we have that
\begin{equation*}
\mathbb P(S\text{ is bad})
\le\binom{s}{s-k+2}p^{s-k+2}
\le2^sp^{s-k+2}.
\end{equation*}
Next, remove from $U_0$ all vertices belonging to bad
separators, obtaining $U$.
Then $|S\setminus U|\ge k-1$ for every minimal separator
$S$ of $T$. Moreover, we have $\mathbb E(|U_0\setminus U|)
\le n\sum_{i\ge k}i\cdot128^ip^{i-k+2}
\le (2k+2)128^kp^2n\le\gamma pn/16.$
By Markov's inequality,
\begin{equation}\label{p3}
\mathbb P\left(|U_0\setminus U|\ge\frac{\gamma pn}{4}\right)
\le\frac{4\mathbb E(|U_0\setminus U|)}{\gamma pn}
\le\frac14.
\end{equation}
Since $\mathbb E(|U_0\cap W_i|)\ge\gamma pn$ for each
$i\in[t]$ and $\mathbb E(|U_0|)=pn$,
by Chernoff's inequality,
\begin{equation}\label{p4}
\mathbb P\left(|U_0\cap W_i|<\frac{\gamma pn}{2}\right)
\le e^{-\gamma pn/8}
\quad\text{and}\quad
\mathbb P(|U_0|>n/2)\le e^{-pn/3}.
\end{equation}
Since $1/4+e^{-pn/3}+n^ce^{-\gamma pn/8}<1$,
by the union bound, \eqref{p3} and \eqref{p4},
there exists a set $U$ with $|U|\le n/2$ and
$|U\cap W_i|\ge |U_0\cap W_i|-|U_0\setminus U|
\ge\gamma pn/4\ge\alpha n$ for each $i\in[t]$.
\end{proof}

\begin{lemma}\label{cor:dominating}
For every integer $k\ge2$ and $0<\varepsilon<1$,
there exist positive integers $m=m(\varepsilon)$ and $n_0$
such that every strongly $k$-connected tournament $T$
on $n\ge n_0$ vertices contains a set $W\subseteq V(T)$
with $|W|\le m$ such that fewer than $\varepsilon n$
vertices outside $W$ are not mixed on $W$, and
$|S\setminus W|\ge k-1$ for every minimal separator $S$
of $T$.
\end{lemma}

\begin{proof}
Choose positive integers $m=m(\varepsilon)$ and $n_0$
such that $1/n_0\ll1/m\ll\varepsilon$ and $1/n_0\ll1/k$.
We first describe two greedy procedures.

Let $X_0=V(T)$. For each $i\ge1$ with
$|X_{i-1}|\ge\varepsilon n/2$, let
$W_i^+=\{v\in X_{i-1}:d^+_{T[X_{i-1}]}(v)\ge |X_{i-1}|/4\}$.
Choose $a_i\in W_i^+$ and let $X_i=N^-_{T[X_{i-1}]}(a_i)$.
By \cref{degree}, at each step, 
$|W_i^+|\ge |X_{i-1}|/3\ge\varepsilon n/6$.
Moreover, $|X_i|=|X_{i-1}|-1-d^+_{T[X_{i-1}]}(a_i)
<3|X_{i-1}|/4$. Since $(3/4)^{m/2}n<\varepsilon n/2$,
the procedure terminates after at most $m/2$ steps.

Similarly, let $Y_0=V(T)$. For each $i\ge1$ with
$|Y_{i-1}|\ge\varepsilon n/2$, let
$W_i^-=\{v\in Y_{i-1}:d^-_{T[Y_{i-1}]}(v)\ge |Y_{i-1}|/4\}$.
Choose $b_i\in W_i^-$ and let $Y_i=N^+_{T[Y_{i-1}]}(b_i)$.
By the same argument, $|W_i^-|\ge\varepsilon n/6$ and this procedure also terminates after at most $m/2$ steps.

Let $\mathcal W$ be the family of all possible sets
$W_i^+$ and $W_i^-$ arising from the two procedures.
Since each step has at most $n$ choices, we have
$|\mathcal W|\le n^{m+1}$.
Apply \cref{lem:prescribed-selection} to $\mathcal{W}$, there exists a set $U$ intersecting every
member of $\mathcal W$ such that $|S\setminus U|\ge k-1$
for every minimal separator $S$ of $T$.

We now carry out the two procedures by choosing
$a_i\in U\cap W_i^+$ and $b_i\in U\cap W_i^-$ at each step.
Suppose that the two procedures terminate after $s$ and
$t$ steps, respectively. Let $A=\{a_1,\ldots,a_s\}$,
$B=\{b_1,\ldots,b_t\}$ and $W=A\cup B$.
Then $|W|\le s+t\le m$. Since $|X_s|,|Y_t|<\varepsilon n/2$
and every vertex outside $W$ that is not mixed on $W$
belongs to $X_s\cup Y_t$, fewer than $\varepsilon n$
vertices outside $W$ are not mixed on $W$.
Moreover, since $W\subseteq U$, we have
$|S\setminus W|\ge|S\setminus U|\ge k-1$
for every minimal separator $S$ of $T$.
\end{proof}

The next lemma bounds the length of shortest paths and the number of vertices they share with minimal separators. The last assertion is a form of the nonseparating shortest-path lemma of Kim, K\"uhn
and Osthus~\cite[Lemma~4.1]{KimKuhnOsthus}, which extends a result of Thomassen~\cite{Thomassen1984}.

\begin{lemma}\label{lem:prescribed-path-length}
Let $T$ be a tournament and let $H$ be a strongly $k$-connected induced subtournament of $T$. Then the following hold.

\textnormal{(i)} Every shortest path in $H$ has at most $|H|/k+2$ vertices.

\textnormal{(ii)} If at most $b$ vertices of $T$ have semidegree greater than $d$, then every shortest path in $H$ has at most $(2d+b)/k+6$ vertices.

\textnormal{(iii)} Every shortest path in $T$ meets every minimal separator of $T$ in at most four vertices.
\end{lemma}

\begin{proof}
Let $P$ be a shortest path from $x$ to $y$ in $H$ of
length $\ell$, and let
$D_i=\{v\in V(H):\dist_H(x,v)=i\}$.
Since each $D_i$ with $1\le i\le\ell-1$ is a separator of $H$, we have $|D_i|\ge k$. Moreover, $D_j\to D_i$ whenever $j\ge i+2$.

(i) Clearly, $|H|\ge k(\ell-1)+2$, we have
$|V(P)|=\ell+1\le |H|/k+2$.

(ii) Let $t=\lfloor d/k\rfloor+3$.
For every $v\in D_i$ with $t\le i\le\ell-t$, we have
$d_H^+(v)\ge(i-2)k>d$ and
$d_H^-(v)\ge(\ell-i-2)k>d$.
Thus $d_T^0(v)\ge d_H^0(v)>d$.
Since at most $b$ vertices of $T$ have semidegree
greater than $d$, we have $k(\ell-2t+1)\le b$.
Consequently,
$|V(P)|=\ell+1\le b/k+2t\le(2d+b)/k+6$.

(iii) Let $P$ be a shortest path in $T$ and let $S$
be a minimal separator of $T$. Then there is a partition $V(T)=X\cup S\cup Y$ with $X,Y\ne\emptyset$ and $X\to Y$.
By \cref{prop:separator}, for any two distinct vertices $u,v\in S$, there exist $x\in X$ and $y\in Y$ such that $uxyv$ is a directed path. Thus $\dist_T(u,v)\le3$,
and hence $|V(P)\cap S|\le4$. 
\end{proof}

\section{Proof of main results}

For an integer $k\ge1$ and a tournament $T$, a set $S\subseteq V(T)$ is a \emph{$k$-separator} of $T$ if there is a partition $(A,B,S)$ of $V(T)$ with $A\to B$ and $|A|,|B|\ge k$. Let $s_k(T)$ denote the minimum size of a $k$-separator of $T$, with $s_k(T)=\infty$ if no such separator exists. An ordered partition $(A,B,S)$ as above is \emph{$k$-good} if $|S|=s_k(T)$. Note that $s_k(T)\ge k$ whenever $T$ is strongly
$k$-connected.

\begin{proposition}\label{obs:separator-boundary}
Let $(A,B,S)$ be a $k$-good partition of a tournament $T$. Then $|N_T^-(U)|\ge|S|$ for every $U\subseteq A$ with $|U|\ge k$, and $|N_T^+(W)|\ge|S|$ for every $W\subseteq B$ with $|W|\ge k$.
\end{proposition}

\begin{proof}
Let $U\subseteq A$ with $|U|\ge k$, and set $B'=V(T)\setminus N_T^-[U]$. Then $U\to B'$, and since $U\subseteq A$ and $A\to B$, we have $B\subseteq B'$ and hence $|B'|\ge|B|\ge k$. Thus $(U,B',N_T^-(U))$ shows that $N_T^-(U)$ is a $k$-separator of $T$, so $|N_T^-(U)|\ge s_k(T)=|S|$. The second inequality follows by symmetry.
\end{proof}

Given a $k$-good partition $(A,B,S)$ of a tournament $T$, a set $U\subseteq A$ is \emph{tight} if $|U|\ge k$ and $|N_T^-(U)|=|S|$. Since $A\to B$ implies $N_T^-(A)\subseteq S$, \cref{obs:separator-boundary} yields $N_T^-(A)=S$, so $A$ is tight.

\begin{proposition}\label{prop:tight-sets}
Let $(A,B,S)$ be a $k$-good partition of a tournament $T$, and let
$U,W\subseteq A$ be tight sets with $|U\cap W|\ge k$. Then
$U\cap W$ and $U\cup W$ are tight, and
$N_T^-[U\cap W]=N_T^-[U]\cap N_T^-[W]$.
\end{proposition}

\begin{proof}
Since $N_T^-[U\cup W]=N_T^-[U]\cup N_T^-[W]$,
$N_T^-[U\cap W]\subseteq N_T^-[U]\cap N_T^-[W]$, and
$|N_T^-[X]|=|X|+|N_T^-(X)|$ for every $X\subseteq V(T)$, applying
\cref{obs:separator-boundary} to $U\cap W$ and $U\cup W$ yields
\begin{align*}
2|S|+|U|+|W|
&=2|S|+|U\cap W|+|U\cup W|
\le|N_T^-[U\cap W]|+|N_T^-[U\cup W]| \\
&\le|N_T^-[U]\cap N_T^-[W]|+|N_T^-[U]\cup N_T^-[W]| \\
&=|N_T^-[U]|+|N_T^-[W]|
=2|S|+|U|+|W|.
\end{align*}
Hence equality holds throughout, so $U\cap W$ and $U\cup W$ are
tight and $N_T^-[U\cap W]=N_T^-[U]\cap N_T^-[W]$.
\end{proof}

\subsection{Large separator}\label{sec:separator}

\begin{lemma}\label{prop:large-separator}
For each integer $k\ge2$, there exists an integer $n_0=n_0(k)$ such that,
for every integer $n\ge n_0$, every strongly $k$-connected tournament $T$ on $n$ vertices with $s_k(T)>11k^2$ admits arbitrary $k$-cycle factors.
\end{lemma}

\begin{proof}
Let
$1/n_0\ll1/m\ll\varepsilon\ll1/k$
and $V=\{v\in V(T):d_T^0(v)<8k\}$.
We have $|V|\le2k-2$. Otherwise, we may assume that there is a $k$-set $X$ of vertices of in-degree at most $8k-1$.
Let $Y=V(T)\setminus(X\cup N_T^-(X))$.
Then $|N_T^-(X)|\le k(8k-1)$ and $X\to Y$.
Since $|Y|=n-|X|-|N_T^-(X)|\ge n-8k^2\ge k$,
the set $N_T^-(X)$ is a $k$-separator of $T$ of size less than $11k^2$, a contradiction.

Now let $T_1=T-V$. Then $\delta^0(T_1)\ge8k-|V|\ge6k+2$.
We claim that $T_1$ is $(5k+4)$-connected. Indeed, if not, there is a partition $V(T_1)=X_1\cup S_1\cup Y_1$ with $X_1,Y_1\ne\emptyset$,
$X_1\to Y_1$ and $|S_1|\le5k+3$. Considering the in-degrees of vertices in $X_1$ and the out-degrees in $Y_1$, we obtain
$|X_1|,|Y_1|\ge\delta^0(T_1)-|S_1|+1\ge k$.
Thus $S_1\cup V$ is a $k$-separator of $T$ on at most $8k^2$ vertices, a contradiction.

We first find a $T_1$-path with internal vertices in $V$. If $V=\emptyset$, take any
edge in $T_1$. Otherwise, take a median order $u_1,\dots,u_{t}$ of $T[V]$, where $t=|V|$. By \cref{med}, this order forms a Hamilton
path from $u_1$ to $u_{t}$, and $d^-_{T[V]}(u_1),d^+_{T[V]}(u_{t})
\le(|V|-1)/2\le k-2$.
Since $\delta^0(T)\ge k$, there are distinct
$a,b\in V(T_1)$ with $au_1,u_{t}b\in E(T)$,
giving the required path.
Let $n_1\ge\cdots\ge n_k\ge3$ be integers with
$\sum_{i=1}^k n_i=n$. In particular, $n_1\ge n/k$.

\begin{claim}\label{c1}
There exist pairwise disjoint sets $U_1,\ldots,U_k$
such that $T[U_i]$ is strongly connected and
$|U_i|\le n_i$ for each $i\in[k]$.
Moreover, letting $H=T-\bigcup_{i=1}^k U_i$,
we have that $H$ is strongly $2$-connected,
and fewer than $\varepsilon n$ vertices of $H$
are not mixed on $U_i$ for every $i\in[k]$
with $|U_i|<n_i$.
\end{claim}

\begin{claimproof}
Let $U_0=V$ and $T_i=T-\bigcup_{j=0}^{i-1}U_j$.
Let $F_i=\{a,b\}$ if $i=1$ and $F_i=\emptyset$
otherwise.
We first describe how to construct a strongly connected set $L_i$ in $T_i$ whenever $T_i$ is large and strongly $r_i$-connected with $7\le r_i\le5k+4$.
Let $W_i\subseteq V(T_i)$ be a set guaranteed by
\cref{cor:dominating} with $|W_i|\le m$.
By \cref{re}, take a Hamilton path of $T_i[F_i\cup W_i]$ and, by the strong connectivity of $T_i$, a shortest path $P_i$ in $T_i$ from the terminal vertex of this
Hamilton path to its initial vertex.
Let $L_i=F_i\cup W_i\cup V(P_i)$.
Then $T[L_i]$ is strongly connected.
Moreover, by the choice of $W_i$ and
\cref{lem:prescribed-path-length}(iii), every minimal
separator $S$ of $T_i$ satisfies
\begin{equation}\label{s}
    |S\setminus L_i|\ge |S\setminus W_i|-|F_i|
    -|S\cap V(P_i)|\ge r_i-|F_i|-5.
\end{equation}

We proceed by induction on $i$ to show that
$U_1,\ldots,U_i$ can be constructed as required
and that $T_{i+1}$ is strongly $(5(k-i)+2)$-connected.
For $i=1$, since $T_1=T-V$ is sufficiently large
and strongly $(5k+4)$-connected, we can construct
$L_1$ as above. Let $U_1=L_1\cup V$.
Since $a,b\in L_1$ and there is an $(a,b)$-path
with internal vertex set $V$, the tournament
$T[U_1]$ is strongly connected.
By \cref{lem:prescribed-path-length}(i), we have
$|U_1|\le n/(5k+4)+m+2+|V|<n/(2k)$.
Since $T_2=T_1-U_1$ and $|T_2|\ge n_1-|U_1|>n/(2k)$,
it follows from \eqref{s} and \cref{prop:connectivity}
that $T_2$ is strongly $(5k-3)$-connected.

Now suppose that $2\le i\le k$ and that
$U_1,\ldots,U_{i-1}$ have been constructed as required. By the induction hypothesis, $T_i$ is strongly $(5(k-i)+7)$-connected.
Since $|T_i|\ge n_1-|U_1|>n/(2k)$, we can construct $L_i$ as above.
If $|L_i|\ge n_i$, let $U_i$ be the vertex set
of a cycle of length $n_i$ in $T[L_i]$, which exists
by \cref{mo}; otherwise let $U_i=L_i$.
Clearly, $T[U_i]$ is strongly connected and
$|U_i|\le n_i$.
Since $U_i\subseteq L_i$, $F_i=\emptyset$ and
$|T_{i+1}|\ge n_1-|U_1|>n/(2k)$, it follows from
\eqref{s} and \cref{prop:connectivity} that
$T_{i+1}$ is strongly $(5(k-i)+2)$-connected.
This completes the induction.

Taking $i=k$, we see that $H=T_{k+1}$ is
strongly $2$-connected.
Moreover, for each $i\in[k]$ with $|U_i|<n_i$,
we have $W_i\subseteq U_i$.
Thus, by the choice of $W_i$, fewer than
$\varepsilon |T_i|\le\varepsilon n$ vertices of
$H$ are not mixed on $U_i$.
\end{claimproof}

In the following, we will enlarge $U_i$ to size $n_i$. Let $X$ be the set of vertices of $H$
that are not mixed on $U_1$.
If $X=\emptyset$, we leave $U_1$ unchanged.
Otherwise, let $D_1$ and $D_t$ be the initial and
terminal strong components of $H[X]$, respectively.
Since $|X|<\varepsilon n<|H|$ and $H$ is strongly
connected, there exist $u,v\in V(H)\setminus X$,
$x\in V(D_1)$ and $y\in V(D_t)$ such that
$ux,yv\in E(H)$.
Thus, for every $z\in X$, there exist a $(u,z)$-path
and a $(z,v)$-path in $H[X\cup\{u,v\}]$.
Since both $u$ and $v$ are mixed on $U_1$,
the tournament $T[U_1\cup X\cup\{u,v\}]$ is strongly
connected. Replace $U_1$ by $U_1\cup X\cup\{u,v\}$.

Now every unused vertex is mixed on $U_1$.
Next, for each $i=2,\ldots,k$, we greedily enlarge
$U_i$ by adding unused vertices mixed on $U_i$ until
$|U_i|=n_i$. 
This is possible since at each step there are
$n-\sum_{j=1}^k|U_j|\ge n_1-|U_1|>\varepsilon n$
unused vertices, fewer than $\varepsilon n$ of which
are not mixed on $U_i$ by \cref{c1}
Finally, add all remaining vertices to $U_1$.
Then $|U_i|=n_i$ and $T[U_i]$ is strongly connected
for each $i\in[k]$.
By \cref{mo}, each $T[U_i]$ contains a Hamilton cycle, yielding the required cycle factor.
\end{proof}

\subsection{Bounded separator}\label{sec:long-cycles}

We first establish two auxiliary lemmas for a $k$-good partition $(A,B,S)$. The first shows that, after removing a suitable vertex from $A$, the remaining vertices can be partitioned into sets of prescribed orders such that every
vertex in each part can be reached from a prescribed vertex set by a path within the corresponding induced subtournament.
An analogous statement holds for $B$.

\begin{lemma}\label{lem:partition-anchor}
Let $k\ge2$ and let $(A,B,S)$ be a $k$-good partition of a
strongly $k$-connected tournament $T$. Let $s_1,\ldots,s_{k-1}$ be distinct vertices of $S$
and let $S_0=S\setminus\{s_1,\ldots,s_{k-1}\}$.
Then the following hold for every $s\in S_0$.

\textnormal{(i)} There exists $a_0\in N_T^+(s)\cap A$ such that,
for any positive integers $c_0,\ldots,c_{k-1}$ with
$c_0\ge10k$ and $\sum_{i=0}^{k-1}c_i=|A|-1$, there is a
partition $A\setminus\{a_0\}=A_0\cup\cdots\cup A_{k-1}$
with $|A_i|=c_i$ such that $T[A_i\cup X_i]$ contains
an $(X_i,v)$-path for every $v\in A_i$, where
$X_0=S_0\cup\{a_0\}$ and $X_i=\{s_i\}$ for $i\in[k-1]$.

\textnormal{(ii)} There exists $b_0\in N_T^-(s)\cap B$ such that,
for any positive integers $c'_0,\ldots,c'_{k-1}$ with
$c'_0\ge10k$ and $\sum_{i=0}^{k-1}c'_i=|B|-1$, there is a
partition $B\setminus\{b_0\}=B_0\cup\cdots\cup B_{k-1}$
with $|B_i|=c'_i$ such that $T[B_i\cup Y_i]$ contains
a $(v,Y_i)$-path for every $v\in B_i$, where
$Y_0=S_0\cup\{b_0\}$ and $Y_i=\{s_i\}$ for $i\in[k-1]$.
\end{lemma}

\begin{proof}
We first prove (i).
Let $\mathcal U$ be the family of tight sets $U\subseteq A$ such that $S_0\subseteq N_T^-(U)$. 
If $|A|\le10k$, any vertex in $N_T^+(s)\cap A$ suffices, since $N_T^-(A)=S$. Hence we may assume that $|A|>10k$.

\begin{claim}\label{c2}
    There exists a vertex $a_0\in N_T^+(s)\cap A$
such that $a_0\in W$ for every $W\in\mathcal U$
with $|W|\ge4k$.
\end{claim}
\begin{claimproof}
    We first find a vertex $a_0\in N_T^+(s)\cap A$.
Choose a smallest $U_0\in\mathcal U$ with $|U_0|\ge3k$.
We claim that $U_0\subseteq N_T^-[W]$ for every
$W\in\mathcal U$ with $|W|\ge4k$.
Indeed, if $u\in U_0\setminus N_T^-[W]$, then $W\to u$,
and hence $W\setminus U_0\subseteq N_T^-(U_0)\setminus S_0$.
Thus $|U_0\cap W|\ge |W|-(k-1)\ge3k$. By \cref{prop:tight-sets}, we have $U_0\cap W\in\mathcal U$. The minimality of $U_0$ implies that $U_0\subseteq W$, a contradiction.

Choose a smallest $W^*\in\mathcal U$ with $U_0\subseteq N_T^-[W^*]$.
For every $W\in\mathcal U$ with $|W|\ge4k$, since
$U_0\subseteq N_T^-[W^*]\cap N_T^-[W]$, we have
$|W^*\cap W|\ge |U_0|-2(k-1)\ge k$.
By \cref{prop:tight-sets}, $W^*\cap W\in\mathcal U$ and
$U_0\subseteq N_T^-[W^*]\cap N_T^-[W]=N_T^-[W^*\cap W]$.
The minimality of $W^*$ implies that $W^*\subseteq W$. Since $s\in S_0\subseteq N_T^-(W^*)$, we may choose $a_0\in N_T^+(s)\cap W^*\subseteq N_T^+(s)\cap A$.
\end{claimproof}

We now apply \cref{thm:local-partition} to obtain the desired partition. 
Let $A'=A\setminus\{a_0\}$ and $Z=\{z_0,\ldots,z_{k-1}\}$ be a set of $k$ new vertices. Construct a digraph $H$ with
$V(H)=A'\cup Z$ by retaining all edges of $T[A']$ and adding an edge $z_iv$ if and only if $v\in N_T^+(X_i)\cap A'$, where $0\le i\le k-1$.

Fix a nonempty set $Z'\subseteq Z$ and let $L_{Z'}$ denote the set of vertices in $A'$ locally connected to $Z'$ in $H$. It suffices to show that $|L_{Z'}|\ge\sum_{z_i\in Z'}c_i$.
If $L_{Z'}=A'$, then clearly
$|L_{Z'}|\ge\sum_{z_i\in Z'}c_i$.
Suppose that $L_{Z'}\ne A'$ and for every $a\in A'\setminus L_{Z'}$.
\begin{claim}\label{c3}
    If $L_{Z'}\ne A'$, then $|A'\setminus L_{Z'}|\le10k-5$ and $z_0\notin Z'$.
\end{claim}
\begin{claimproof}

No vertex in $Z'$ sends an edge to $a$, and the maximum number of pairwise internally disjoint $(Z',a)$-paths is at most $|Z'|-1$. By \cref{menger}, applied after identifying the roots in $Z'$, there exists a set
$F\subseteq A'\setminus\{a\}$ with $|F|\le |Z'|-1$
such that $H-F$ contains no $(Z',a)$-path.
Let $U$ consist of all vertices $u\in A'\setminus F$
for which $H-F$ contains no $(Z',u)$-path.

Clearly, $a\in U$ and no vertex in $Z'$ sends an edge to $U$.
Moreover, for every vertex $v\in A'\setminus(U\cup F)$, there exists a $(Z',v)$-path in $H-F$, and hence $v$ sends no edge to $U$ by the definition of $U$. Thus $N_{T[A']}^-(U)\subseteq F$.
By the construction of $H$ and since $A\to B$, we have $N_T^-(U)\subseteq F\cup\bigcup_{z_i\notin Z'}X_i$. Since $|X_i\setminus S_0|=1$ for each $0\le i\le k-1$, we obtain
\begin{equation}\label{nt}
|N_T^-(U)\setminus S_0|\le |F|+k-|Z'|\le k-1.
\end{equation}

If $|U|\ge4k$, then by \cref{obs:separator-boundary}
and \eqref{nt}, we have
$|S|\le |N_T^-(U)|
\le |N_T^-(U)\setminus S_0|+|S_0|\le |S|$.
Thus $U\in\mathcal U$, contradicting \cref{c2}
since $a_0\notin U$.
Hence $|U|<4k$, and by \eqref{nt},
$d_{T[A]}^-(a)\le |U|-1+|N_T^-(a)\cap(A\setminus U)|
\le |U|-1+|N_T^-(U)\setminus S_0|\le5k-3$. 
Since $a\in A'\setminus L_{Z'}$ was arbitrary,
every vertex of $A'\setminus L_{Z'}$ has in-degree
at most $5k-3$ in $T[A]$.
By \cref{degree}, $|A'\setminus L_{Z'}|\le10k-5$.


If $z_0\in Z'$, then $N_T^-(U)\cap S_0=\emptyset$,
and hence by \eqref{nt}, $|N_T^-(U)|\le k-1$.
Since $U\ne\emptyset$ and $U\to B$, there is no
$(B,U)$-path in $T-N_T^-(U)$, contrary to the strong
$k$-connectivity of $T$.
Thus $z_0\notin Z'$. 
\end{claimproof}

Since $c_0\ge10k$, by \cref{c3},
we obtain $\sum_{z_i\in Z'}c_i\le |A'|-c_0
\le |A'|-10k+5\le |L_{Z'}|$, the desired partition follows from \cref{thm:local-partition}. This completes the proof of (i). 

Using the same argument as in the proof above, we obtain (ii).
\end{proof}

To handle the case where $B$ is small, we use the following lemma.

\begin{lemma}\label{lem:residual-path}
Let $k\ge2$ and let $(A,B,S)$ be a $k$-good partition of a strongly $k$-connected tournament $T$. Then there exists a matching $M$ of size $k-1$ from $B$ to $S$ such that $T[B\cup S]-V(M)$ contains a $(B,S)$-Hamilton path.
\end{lemma}

\begin{proof}
Let $w\notin V(T)$ be a new vertex and define an auxiliary tournament $T^*$ with vertex set $V(T^*)=B\cup S\cup\{w\}$ and
edge set $E(T^*)=E(T[B\cup S])\cup\{wb:b\in B\}\cup\{sw:s\in S\}.$

We first claim that there exists a matching $M_0$ of size $k$ from
$B$ to $S$. Otherwise, by \cref{ko}, there exists a vertex cover
$X$ of the edges from $B$ to $S$ of size at most $k-1$.
Since $A\to B$ and $|A|,|B|\ge k$, there is no
$(B\setminus X,A\setminus X)$-path in $T-X$,
contradicting the strong $k$-connectivity of $T$.

Let $M=\{b_is_i:i\in[k-1]\}$ be a matching from $B$ to $S$ such that $|V(F)\cap S|$ is maximum and, subject to this,
$|V(F)|$ is maximum, where $F$ is the strong component
of $T^*-V(M)$ containing $w$.
Take an edge $bs\in M_0$ with $b\in B$ and $s\in S$.
Then $T^*-V(M_0\setminus\{bs\})$ contains the triangle $wbsw$. By the choice of $M$, we have $V(F)\cap S\ne\emptyset$.

\begin{claim}\label{c4}
Every unmatched vertex in $S$ belongs to $F$.
\end{claim}
\begin{claimproof}
Suppose that there exists a vertex
$u\in S\setminus(V(M)\cup V(F))$. Then $u\to V(F)$,
since $uw\in E(T^*)$ and any edge from $F$ to $u$
would imply that $u\in V(F)$.
By the minimality of $|S|$, there exists a vertex
$b_1\in B$ such that $b_1u\in E(T^*)$.
Note that $b_1\in V(M)$, since otherwise $wb_1uw$
would be a cycle in $T^*-V(M)$, implying that
$u\in V(F)$, a contradiction.
Let $b_1s_1\in M$ be the matching edge incident with $b_1$.

Since $F$ is strong and $V(F)\cap S\ne\emptyset$,
by construction, there exists a $(w,S)$-path in $F$
containing an edge $b_1’s_1'$ with $b_1'\in B$ and $s_1'\in S$.
Consider the matching
$M_1=(M\setminus\{b_1s_1\})\cup\{b_1's_1'\}$,
and let $F'$ be the strong component of $T^*-V(M_1)$
containing $w$.
The cycles $wb_1uw$ and $wb_1s_1w$ imply that
$u,s_1\in V(F')$.
Moreover, for every vertex
$v\in (V(F)\cap S)\setminus\{s_1'\}$,
since $u\to V(F)$ and $vw\in E(T^*)$,
there is a cycle $uvwb_1u$ in $T^*-V(M_1)$.
Thus $v\in V(F')$.
Consequently, $|V(F')\cap S|\ge |V(F)\cap S|+1$,
contradicting the choice of $M$.
\end{claimproof}

\begin{claim}\label{c5}
Every unmatched vertex in $B$ belongs to $F$.
\end{claim}
\begin{claimproof}
Let $U=B\setminus(V(M)\cup V(F))$ and suppose that
$U\ne\emptyset$.
Define an auxiliary digraph $D$ with vertex set
$V(D)=U\cup\{b_i:i\in[k-1]\}$ where $ub_i\in E(D)$
if and only if $u\ne b_i$ and $us_i\in E(T^*)$.
Let $U^*$ consist of $U$ and all vertices $v\in V(D)\setminus U$ such that $D$ contains a $(U,v)$-path.

We first show that $V(F)\to U^*$.
Suppose that there exists a vertex $u\in U^*$ sending
an edge to $F$. If $u\in U^*\setminus U$, then by the
definition of $U^*$, there exists a path
$ab_{i_1}\cdots b_{i_t}$ in $D$ with $a\in U$ and
$b_{i_t}=u$. By the construction of $D$,
$as_{i_1},b_{i_1}s_{i_2},\ldots,b_{i_{t-1}}s_{i_t}
\in E(T^*)$. Let
$M'=\big(M\setminus\{b_{i_j}s_{i_j}:j\in[t]\}\big)
\cup\{as_{i_1}\}\cup\{b_{i_j}s_{i_{j+1}}:j\in[t-1]\}$.
If $u\in U$, let $M'=M$.
In either case, $M'$ is a matching of size $k-1$ with
$u\notin V(M')$, $V(M')\cap S=V(M)\cap S$
and $V(M')\cap V(F)=\emptyset$.
Since $wu\in E(T^*)$ and $u$ sends an edge to $F$,
the strong component of $T^*-V(M')$ containing $w$
contains $V(F)\cup\{u\}$, contradicting the choice of $M$.
Hence $V(F)\to U^*$.

By \cref{c4} and the definition of $U$, we have
$V(T^*)=V(F)\cup U^*\cup(V(M)\setminus U^*)$.
Thus $N_{T^*}^+(U^*)\subseteq V(M)\setminus U^*$.
For any $s_i\in N_{T^*}^+(U^*)$, choose a vertex
$u\in U^*$ such that $us_i\in E(T^*)$.
Suppose that $b_i\notin U^*$. Then $u\ne b_i$,
and hence $ub_i\in E(D)$ by the definition of $D$.
Since $u\in U^*$, there exists a $(U,b_i)$-path in $D$,
contradicting the definition of $U^*$.
Thus $b_i\in U^*$ and consequently
$b_i\notin N_{T^*}^+(U^*)$.
Therefore, for every $i\in[k-1]$, at most one of
$b_i$ and $s_i$ belongs to $N_{T^*}^+(U^*)$,
implying that $|N_{T^*}^+(U^*)|\le k-1$.

Since $U^*\subseteq B$ and $A\to B$, by the construction
of $T^*$, we have $|N_T^+(U^*)|=|N_{T^*}^+(U^*)|\le k-1$. Since $U^*\ne\emptyset$
and $A\cap(U^*\cup N_T^+(U^*))=\emptyset$,
there is no $(U^*,A)$-path in $T-N_T^+(U^*)$,
contradicting the strong $k$-connectivity of $T$.
\end{claimproof}
By \cref{c4,c5}, $T^*-V(M)$ is strongly connected
and hence contains a Hamilton cycle.
By the construction of $T^*$, deleting $w$ from this cycle
yields a $(B,S)$-Hamilton path in $T[B\cup S]-V(M)$,
as desired.
\end{proof}

We now prove the bounded-separator case. If both sides of a minimum
$k$-good separator are large, we use \cref{lem:partition-anchor}
and its dual. If one side is small, we use \cref{lem:residual-path}
on that side.

\begin{lemma}\label{thm:long-cycles}
For each integer $k\ge2$, there exists an integer $n_0=n_0(k)$ such that,
for every integer $n\ge n_0$, every strongly $k$-connected tournament
$T$ on $n$ vertex with $s_k(T)\le11k^2$ admits arbitrary $k$-cycle factors.
\end{lemma}

\begin{proof}
Let $0<1/n_0\ll 1/k\ll 1$ and let
$n_1\ge\dots\ge n_k\ge3$ be positive integers with
$\sum_{i=1}^{k}n_i=n$. Let $(A,B,S)$ be a $k$-good
partition of $T$. 

\smallskip

\noindent \textbf{Case 1. }$|A|,|B|\ge11k$.

Let $s_2,\ldots,s_k\in S$ and $S_1=S\setminus\{s_2,\ldots,s_k\}$.
and $P$ be an $(x,y)$-Hamilton path of $T[S_1]$
(note that $P$ is trivial if $|S_1|=1$).
Choose $a_1\in N_T^+(y)\cap A$ and
$b_1\in N_T^-(x)\cap B$ as guaranteed by
\cref{lem:partition-anchor}(i) and (ii), respectively.
Since $A\to B$, we obtain a cycle $C_1=xPy a_1b_1x$.

Since $|C_1|=|S_1|+2\le11k^2+1$ and $n_1\ge n/k$,
we have $n_1-|C_1|\ge20k$.
Moreover, $n_i\ge3$ for each $2\le i\le k$.
Thus, by choosing integers $\alpha_1,\ldots,\alpha_k$
with $10k\le\alpha_1\le n_1-|C_1|-10k$ and
$1\le\alpha_i\le n_i-2$ for each $2\le i\le k$,
the sum $\sum_{i=1}^{k}\alpha_i$ can attain every
integer from $11k-1$ to $|A|+|B|-11k-1$.
Since $|A|,|B|\ge11k$, we can choose such integers
with $\sum_{i=1}^{k}\alpha_i=|A|-1$.
Let $\beta_1=n_1-|C_1|-\alpha_1$ and
$\beta_i=n_i-1-\alpha_i$ for each $2\le i\le k$.
Then $\beta_1\ge10k$, $\beta_i\ge1$ for each
$2\le i\le k$, and $\sum_{i=1}^{k}\beta_i=|B|-1$.

By \cref{lem:partition-anchor}, there this  partitions
$A\setminus\{a_1\}=A_1\cup\dots\cup A_k$ with $|A_i|=\alpha_i$ and
$B\setminus\{b_1\}=B_1\cup\dots\cup B_k$ with $|B_i|=\beta_i$ such that every vertex of $A_1$
can be reached from $V(C_1)$ in $T[V(C_1)\cup A_1]$,
and every vertex of $B_1$ can reach $V(C_1)$ in
$T[V(C_1)\cup B_1]$ and $A\to B$ the subtournament $T[V(C_1)\cup A_1\cup B_1]$ is strongly connected.

For each $2\le i\le k$, every vertex of $A_i$ can be reached
from $s_i$ in $T[A_i\cup\{s_i\}]$, and every vertex of $B_i$
can reach $s_i$ in $T[B_i\cup\{s_i\}]$.
$T[A_i\cup B_i\cup\{s_i\}]$ is also strongly connected.
By \cref{mo}, each of these $k$ subtournaments contains
a Hamilton cycle, and, the sets $V(C_1)\cup A_1\cup B_1$ and
$\{s_i\}\cup A_i\cup B_i$ for $2\le i\le k$ form a partition of $V(T)$ into sets of sizes $n_1,\ldots,n_k$.yielding the required cycle factor.

\smallskip

\noindent \textbf{Case 2. }$\min\{|A|,|B|\}<11k$.

We may assume that $k\le|B|<11k$.
By \cref{lem:residual-path}, there is a matching
$M=\{b’_is’_i:2\le i\le k\}$ from $B$ to $S$ such that
$T[B\cup S]-V(M)$ contains a Hamilton path $P$ from
$x\in B$ to $y\in S$.
Let $S'_1=S\setminus\{s’_2,\ldots,s'_k\}$ and note
that $y\in S'_1$.
By \cref{lem:partition-anchor}(i), there exists a vertex $a_1\in N_T^+(y)\cap A$.
Since $A\to B$, we obtain a cycle $C_1=xPy a_1x$ and
note that $n_1-|C_1|\ge10k$.
By \cref{lem:partition-anchor}(i), there exists a partition
$A\setminus\{a_1\}=A_1\cup\cdots\cup A_k$ such that
$|A_1|=n_1-|C_1|$ and $|A_i|=n_i-2$ for each $2\le i\le k$ such that $T[A_1\cup S'_1\cup\{a_1\}]$ contains an $(S'_1\cup\{a_1\},v)$-path for every $v\in A_1$, and
$T[A_i\cup\{s'_i\}]$ contains an $(s'_i,v)$-path for every $v\in A_i$ and each $2\le i\le k$.

As in Case 1, the tournaments
$T[V(C_1)\cup A_1]$ and $T[A_i\cup\{b'_i,s'_i\}]$ for
$2\le i\le k$ are strongly connected and have
$n_1,\ldots,n_k$ vertices, respectively.
By \cref{mo}, each contains a Hamilton cycle, yielding
the required cycle factor.
\end{proof}

\subsection{Nonseparating sets for specified vertices}\label{sec:prescribed-vertices}
We adapt the nonseparating shortest-path argument of Thomassen~\cite{Thomassen1984} and Kim, K\"uhn and Osthus~\cite{KimKuhnOsthus} to paths that avoid all but one specified vertex. The following lemma finds a vertex set containing exactly one specified vertex and inducing a strongly connected subtournament, while controlling the loss of strong connectivity upon its deletion.

\begin{lemma}\label{lem:prescribed-rooted-path}
Let $k\ge8$ be an integer and let $T$ be a strongly $k$-connected tournament. Suppose that $X\subseteq V(T)$ and
$W\subseteq V(T)\setminus X$ satisfy $1\le|X|\le k-6$ and $|W|\ge2^{|X|}(k+2)$, and let $\ell_x\ge3$ be an integer for each $x\in X$. Then there exist $x\in X$, $w\in W$, a path $P$ that is either a shortest $(w,x)$-path or a shortest $(x,w)$-path in $T-(X\setminus\{x\})$, and a set $U\subseteq V(T)$ with $U\cap X=\{x\}$ such that $T[U]$ is strongly connected and one of the following holds:

\textnormal{(i)} $|U|=\ell_x$, $|U\setminus V(P)|\le2$, and $T-U$ is strongly $(k-7)$-connected;

\textnormal{(ii)} $U=V(P)$, $|U|\le\ell_x-2$, and $T-U$ is strongly $(k-5)$-connected.
\end{lemma}

\begin{proof}
Choose a largest subset $W'\subseteq W$ whose vertices all have the same in-neighbourhood $X^+$ in $X$, and set $X^-=X\setminus X^+$. Then $X^+\to W'\to X^-$. Since $X$ has $2^{|X|}$ subsets, the pigeonhole principle gives $|W'|\ge|W|/2^{|X|}\ge k+2$. For every $z\in X$, the tournament $T-(X\setminus\{z\})$ is strongly $(k-|X|+1)$-connected and hence strongly connected, so $T$ contains a path from $W'$ to $X^+$ or from $X^-$ to $W'$ meeting $X$ only at one endvertex. Choose a shortest such path $P$. By reversing all edges of $T$ if necessary, we may assume that $P=p_0p_1\cdots p_m$ is a $(w,x)$-path with $p_0=w\in W'$ and $p_m=x\in X^+$. Write $H=T-(X\setminus\{x\})$. Then $P$ is a shortest $(w,x)$-path in $H$. Since $x\in X^+$ and $w\in W'$, we have $xw\in E(T)$, and thus $m\ge2$. Moreover, the minimality of $P$ ensures that $V(P)\cap W'=\{w\}$ and $p_jp_i\in E(T)$ for all $0\le i,j\le m$ with $j\ge i+2$. In particular, for every $0\le i\le m-2$, $p_i\cdots p_mp_i$ is a cycle, so $T[\{p_i,\ldots,p_m\}]$ is strongly connected.

We next show that $T-Y$ is strongly $(k-5)$-connected for every $Y\subseteq V(P)$ by applying \cref{prop:connectivity}. First, since $H$ is strongly $(k-|X|+1)$-connected with $k-|X|+1\ge7$, \cref{lem:prescribed-path-length}(i) gives $|P|\le|H|/7+2$. Moreover, $|H|>|W|\ge2k+4$, so $|T-V(P)|\ge|H-V(P)|\ge6|H|/7-2>k-5$. Next, suppose for a contradiction that $T$ has a minimal separator $S$ with $|S\setminus V(P)|\le k-6$. Since $|S|\ge k$, we have
$|S\cap V(P)|\ge6$, and thus $S$ contains at least five vertices of $V(P)\setminus\{x\}$. Hence there exist $p_i,p_j\in S$ with $0\le i<j<m$ and $j-i\ge4$, which in particular implies $p_jw\in E(T)$. Let $V(T)=A\cup S\cup B$ be a partition with $A,B\ne\emptyset$ and $A\to B$. By \cref{prop:separator} and $A\to B$, there exist $a\in A$ and $b\in B$ such that $p_ia,ab,bp_j\in E(T)$. If $a,b\notin X$, then $p_0\cdots p_iabp_j\cdots p_m$ is a $(w,x)$-walk of length at most $m-1$ in $H$, contradicting the minimality of $P$. Moreover, $p_0\cdots p_ia$ is a walk from $W'$ to $X^+$ when $a\in X^+$, as is $p_0\cdots p_iab$ when $a\notin X$ and $b\in X^+$. Likewise, $bp_jw$ is a walk from $X^-$ to $W'$ when $b\in X^-$, as is $abp_jw$ when $a\in X^-$ and $b\notin X$. Each of these four walks has length less than $m$ and meets $X$ only at an endvertex, so it contains a shorter path contradicting the choice of $P$. Hence $a\in X^-$ and $b\in X^+$. Since $V(P)\cap W'=\{w\}$ and $|S\setminus V(P)|\le k-6$, we have $|S\cap W'|\le k-5<|W'|$, so
there exists $w'\in W'\setminus S\subseteq A\cup B$. Then $w'a,bw'\in E(T)$, contradicting $A\to B$ whether $w'\in A$ or $w'\in B$. Therefore $|S\setminus V(P)|\ge k-5$ for every minimal separator $S$ of $T$. Together with $|T-V(P)|>k-5$, \cref{prop:connectivity} implies that $T-Y$ is strongly $(k-5)$-connected for every $Y\subseteq V(P)$.

It remains to construct $U$. If $\ell_x\le|P|$, set $U=\{p_{m-\ell_x+1},\ldots,p_m\}$. Then $U\subseteq V(P)$,
$U\cap X=\{x\}$, and $|U|=\ell_x$. Since $0\le m-\ell_x+1\le m-2$, the subtournament $T[U]$ is strongly connected, while $T-U$ is strongly $(k-5)$-connected, giving~(i). If $\ell_x\ge|P|+2$, then $U=V(P)$ immediately satisfies~(ii). Suppose now that $\ell_x=|P|+1$. If some vertex $v\in V(H)\setminus V(P)$ is mixed on $V(P)$, let $U=V(P)\cup\{v\}$. Then $U\cap X=\{x\}$, $|U|=\ell_x$, and $|U\setminus V(P)|=1$. Moreover, $T[U]$ is strongly connected, and $T-U=(T-V(P))-\{v\}$ is strongly $(k-6)$-connected, giving~(i). Otherwise, $V(H)\setminus V(P)$ partitions into $A'$ and $B'$ with
$A'\to V(P)\to B'$. Since $H$ is strongly connected and $|A'\cup B'|=|H-V(P)|>k-5\ge3$, both $A'$ and $B'$ are nonempty, and there exists an edge $b'a'\in E(T)$ with $b'\in B'$ and $a'\in A'$, as otherwise $A'\cup V(P)\to B'$. Set $U=(V(P)\setminus\{w\})\cup\{a',b'\}$. Then $U\cap X=\{x\}$, $|U|=|P|+1=\ell_x$, and $|U\setminus V(P)|=2$. Furthermore, $a'p_1\cdots p_mb'a'$ is a Hamilton cycle of $T[U]$, so $T[U]$ is strongly connected. Deleting $a'$ and $b'$ from the strongly $(k-5)$-connected tournament $T-(V(P)\setminus\{w\})$ leaves $T-U$ strongly $(k-7)$-connected, establishing~(i).
\end{proof}

\subsection{\texorpdfstring{Proofs of Theorems \ref{thm:main} and \ref{thm:prescribed-vertices}}{Proof of Theorems \ref{thm:main} and \ref{thm:prescribed-vertices}}}\label{subsec:proof-main-results}

\begin{proof}[\textbf{Proof of \cref{thm:main}}]
For $k=1$, the result holds with $n_0(1)=3$ by \cref{mo}. For $k\ge2$, let $n_0(k)$ be the maximum of the two integers given by \cref{prop:large-separator,thm:long-cycles}, and let $T$ be a strongly $k$-connected tournament on $n\ge n_0(k)$ vertices. Then $T$ admits arbitrary $k$-cycle factors by \cref{prop:large-separator} if $s_k(T)>11k^2$, and by \cref{thm:long-cycles} otherwise.
\end{proof}

\begin{proof}[\textbf{Proof of \cref{thm:prescribed-vertices}}]
If $k=1$, the assertion follows from \cref{mo}. Assume now that $k\ge2$, and choose positive integers $m,n_0$ and positive constants $\alpha,\varepsilon$ such that $1/n_0\ll1/m\ll\varepsilon\ll\alpha\ll1/k$. Let $0\le s\le k$, let $T$ be a strongly $(k+10s)$-connected tournament on $n\ge n_0$ vertices, let $n_1,\ldots,n_k\ge3$ satisfy $\sum_{i=1}^{k}n_i=n$, and let $v_1,\ldots,v_s\in V(T)$ be distinct. If $s=0$, the result follows from \cref{thm:main}, so assume that $s\ge1$.

\medskip
\noindent\textbf{Step 1: Constructing initial sets.}
Set $M=2^k(11k+2)$. Starting with $G=T$, $X=\{v_1,\ldots,v_s\}$, and $r=k+10s$, we construct pairwise disjoint sets $U_1,\ldots,U_s$ in $s$ iterations so that $v_i\in U_i$ and $T[U_i]$ is strongly connected for each $i\in[s]$, calling $U_i$ \emph{finished} if $|U_i|=n_i$ and \emph{unfinished} otherwise. At the start of each iteration, suppose that $G$ is strongly $r$-connected, $|G|\ge2^{-(s-|X|)}n$, and each of the $s-|X|$
previous iterations decreased $r$ by $5$ or $7$. This holds at the first iteration. Hence $k+3s+7|X|=k+10s-7(s-|X|)\le r\le k+10s\le11k$, so $r\ge8$ and $1\le|X|\le r-6$. 

Let $W\subseteq V(G)\setminus X$ be a set of $M$ vertices of largest semidegree in $G$, and let
$d=\min_{v\in W}d_G^0(v)$. By choice of $W$, every vertex outside $X\cup W$ has semidegree at
most $d$ in $G$. Thus at most $|X\cup W|\le M+k$ vertices of $G$ have semidegree greater than $d$. By \cref{degree}, at most $4d+2$ vertices of $G$ have semidegree at most $d$, so $|G|-|X|-M\le4d+2$ and hence $d\ge|G|/5$.
Since $|W|=M\ge2^{|X|}(r+2)$, applying \cref{lem:prescribed-rooted-path} to $G$ with $X$, $W$, and the lengths $n_i$ for $v_i\in X$ yields $v_i\in X$, $w_i\in W$, a path $P$, and a set $U_i$ with $U_i\cap X=\{v_i\}$. Note that if $U_i$ is
unfinished, then (ii) implies that $U_i=V(P)$, so $w_i\in U_i$ and $|U_i|\le n_i-2$. Because $P$ is a shortest path in the strongly $(r-|X|+1)$-connected tournament $G-(X\setminus\{v_i\})$ and
$r-|X|+1\ge7$, \cref{lem:prescribed-path-length}(i) gives $|P|\le|G|/7+2$, and thus $|U_i|\le|P|+2\le|G|/7+4<|G|/2$. Moreover, $G-U_i$ is strongly $(r-7)$-connected if $U_i$ is finished and strongly $(r-5)$-connected otherwise. Replacing $G$ by $G-U_i$, $X$ by $X\setminus\{v_i\}$, and $r$ by $r-7$ or $r-5$ accordingly preserves these properties for the next iteration. After all $s$ iterations, the remaining tournament has at least $2^{-s}n$ vertices and is strongly $r$-connected. If $t$ of the sets $U_1,\ldots,U_s$ are unfinished, then $r=k+10s-7(s-t)-5t\ge k+5t$, so the remaining tournament is strongly $(k+5t)$-connected.

\medskip
\noindent\textbf{Step 2: Enlarging unfinished sets.}
We enlarge the unfinished sets one by one in their order of construction. When $t\ge1$ unfinished sets remain to be enlarged, let $U_i$ be the next one and let $H$ be the remaining tournament. Suppose that $H$ is strongly $(k+5t)$-connected and that each earlier enlargement removed fewer than half the remaining vertices. This holds at the start by Step~1. Since Step~1 left at least $2^{-s}n$ vertices and fewer than $s$ enlargements preceded this one, we have $|H|\ge2^{-2s}n\ge2^{-2k}n$. Assume for now that $w_i$ is mixed on $V(H)$, which we verify at the end of this step.

Apply \cref{cor:dominating} to $H$ to obtain a set $W\subseteq V(H)$ with $|W|\le m$ such that fewer than $\varepsilon|H|$ vertices of $H-W$ are not mixed on $W$ and $|S\setminus W|\ge k+5t-1$ for every
minimal separator $S$ of $H$. By \cref{re}, $T[U_i\cup W]$ has a Hamilton path, say from $a$ to $b$. Let $a'=w_i$ if $a\in U_i$ and $a'=a$ otherwise, and define $b'$ analogously. Since $H$ is strongly
connected and $w_i$ is mixed on $V(H)$, the tournament $T[V(H)\cup\{w_i\}]$ is also strongly connected. Choose a shortest $(b',a')$-path $P$ in $H$ if $a',b'\in V(H)$, and in $T[V(H)\cup\{w_i\}]$ otherwise, allowing a trivial path when $a'=b'=w_i$. Since $T[U_i]$ is strongly connected, joining the Hamilton path from $a$ to $b$, a $(b,b')$-path in $T[U_i]$ if $b\ne b'$, the
$(b',a')$-path $P$, and an $(a',a)$-path in $T[U_i]$ if $a'\ne a$ yields a closed walk covering $L_0=U_i\cup W\cup V(P)$, so $T[L_0]$ is strongly connected.

Since $w_i$ is not an internal vertex of $P$, the subdigraph $P-\{w_i\}$ is a shortest path in $H$ whenever it is nonempty. By \cref{lem:prescribed-path-length}(i) and $k+5t\ge7$, we have
$|P-\{w_i\}|\le|H|/7+2$, and hence $|L_0\setminus U_i|\le|W|+|P-\{w_i\}|\le m+|H|/7+2<|H|/2$.
Moreover, for every minimal separator $S$ of $H$, \cref{lem:prescribed-path-length}(iii) gives
$|V(P)\cap S|=|V(P-\{w_i\})\cap S|\le4$, so $|S\setminus(L_0\setminus U_i)|\ge|S\setminus W|-4\ge k+5(t-1)$. Because $|H-(L_0\setminus U_i)|>|H|/2>k+5(t-1)\ge k$, \cref{prop:connectivity} implies that deleting any subset of $L_0\setminus U_i$ from $H$ leaves a strongly $(k+5(t-1))$-connected tournament with more than $|H|/2$ vertices.

If $|L_0|\le n_i$, then since $W\subseteq L_0$, fewer than $\varepsilon|H|\le\varepsilon n$ vertices of $H-(L_0\setminus U_i)$ are not mixed on $L_0$. In this case, remove $L_0\setminus U_i$ from $H$ and replace $U_i$ by $L_0$, which finishes $U_i$ if $|L_0|=n_i$. Otherwise $|L_0|>n_i$. Choose a largest subset $L\subseteq L_0$ containing $U_i$ such that $|L|\le n_i$ and $T[L]$ is strongly connected. We claim that $|L|=n_i$. Suppose for a contradiction that $|L|<n_i$. Then no vertex of $L_0\setminus L$ is mixed on $L$, as adding it would preserve strong connectivity. Thus $L_0\setminus L$ is the
disjoint union of two sets $A$ and $B$ with $A\to L\to B$. Since $T[L_0]$ is strongly connected and $L_0\setminus L\ne\emptyset$, there exist $x\in A$ and $y\in B$ with $yx\in E(T)$. Let $L'=L\cup\{x,y\}$ if $|L|\le n_i-2$, and otherwise let $L'=(L\setminus\{z\})\cup\{x,y\}$ for some $z\in L\setminus U_i$, which exists since $|U_i|\le n_i-2<|L|$. Then $U_i\subseteq L'\subseteq L_0$ and $|L|<|L'|\le n_i$. Since $L'\setminus\{x,y\}\supseteq U_i$ is nonempty and every $u\in L'\setminus\{x,y\}$ lies on the cycle $xuyx$, the tournament $T[L']$ is strongly connected, contradicting the maximality of $L$. Thus $|L|=n_i$, so removing $L\setminus U_i$ from $H$ and replacing $U_i$ by $L$ finishes $U_i$. In either case, a subset of $L_0\setminus U_i$ is removed from $H$, so the remaining tournament is strongly $(k+5(t-1))$-connected and has more than $|H|/2$ vertices.

It remains to verify that $w_i$ is mixed on $V(H)$ at the start of each enlargement. Fix an unfinished set $U_i$, suppose that all earlier unfinished sets have already been enlarged, and let $H$ be the remaining tournament. In the iteration of Step~1 that yielded $U_i$, write $G_i$ for $G$ and $d_i$ for $d$, and let $p$ be the number of unfinished sets constructed earlier. By Step~1, at most $k+M$ vertices of $G_i$ have semidegree greater than $d_i$.

We bound $|V(G_i)\setminus V(H)|$ by counting the vertices removed in Step~1 and in Step~2 separately. First, consider the iterations of Step~1 from the construction of $U_i$ to the end. Since $U_i$ itself is unfinished, at least $p+1$ sets are unfinished after Step~1, so Step~1 ends with $r\ge k+5(p+1)$. In any such iteration, let $G$ be the current tournament, let $X$ be the set of remaining specified vertices, and let $v\in X$ be the chosen vertex. As each of the $|X|$ remaining iterations decreases $r$ by $5$ or $7$, the tournament $G$ is strongly $(k+5(p+1)+5|X|)$-connected, so $G-(X\setminus\{v\})$ is strongly $(k+4|X|+5p+6)$-connected, and hence strongly $(k+4(|X|+p))$-connected. This iteration deletes a shortest path in $G-(X\setminus\{v\})$ and at most two other vertices, \cref{lem:prescribed-path-length}(ii) shows that it removes at most $(2d_i+k+M)/(k+4(|X|+p))+8\le 2d_i/(k+4(|X|+p))+k+M+8$ vertices from $G_i$. Moreover, at least $p$ of the $s$ iterations of Step~1 preceded the construction of $U_i$, the integer $j=|X|+p$ takes distinct values in $\{p+1,\ldots,s\}$, so these iterations remove at most $\sum_{j=p+1}^{s}\bigl(2d_i/(k+4j)+k+M+8\bigr)$ vertices from $G_i$. 

Next, since Step~2 enlarges the unfinished sets in their order of construction, exactly $p$ enlargements precede that of $U_i$. At any of these $p$ enlargements, let $t$ be the number of unfinished sets remaining to be enlarged and let $F$ be the remaining tournament. Then $F$ is strongly $(k+5t)$-connected, and hence strongly $(k+4t)$-connected. This enlargement removes at most $m$ vertices together with the vertices of at most one shortest path in $F$, so \cref{lem:prescribed-path-length}(ii) implies that at most $(2d_i+k+M)/(k+4t)+m+6\le 2d_i/(k+4t)+k+M+m+6$ vertices are removed. Because $t$ decreases by $1$ at each enlargement and $t\ge1$, it takes $p$ distinct positive integer values. Since $1/(k+4t)$ is decreasing in $t$, these $p$ enlargements remove at most $\sum_{j=1}^{p}\bigl(2d_i/(k+4j)+k+M+m+6\bigr)$ vertices from $G_i$.

Adding the two bounds we obtain $|V(G_i)\setminus V(H)|\le\sum_{j=1}^{s}\bigl(2d_i/(k+4j)+k+M+m+6\bigr)$.
Since $s\le k$,
\[
\sum_{j=1}^{s}\frac{1}{k+4j}
<\int_{0}^{s}\frac{dx}{k+4x}
=\frac{1}{4}\ln\frac{k+4s}{k}
\le\frac{\ln 5}{4}.
\]
As $d_i\ge|G_i|/5\ge2^{-s}n/5$ and $\ln 5<2$, it follows that $|V(G_i)\setminus V(H)|<(\ln 5)d_i/2+s(k+M+m+6)<d_i$. Since $d_{G_i}^0(w_i)\ge d_i$, the vertex $w_i$ still has both an in-neighbour and an out-neighbour in $H$, so $w_i$ is mixed on $V(H)$. Thus every unfinished set can be enlarged in turn, and after Step~2 the remaining tournament is strongly $k$-connected and has at least $2^{-2s}n\ge2^{-2k}n$ vertices.

\smallskip
\noindent\textbf{Step 3: Completing the cycle factor.}
Let $H=T-\bigcup_{i=1}^{s}U_i$ be the remaining tournament after Step~2. For each unfinished set $U_i$, set $\ell_i=n_i-|U_i|$, and recall that fewer than $\varepsilon n$ vertices of $H$ are not mixed on $U_i$. Let $I=\{i\in[s]:U_i\text{ is unfinished and }\ell_i\le\varepsilon n\}$. If $I=\emptyset$, set $H'=H$. Otherwise, for each $i\in I$, let $W_i$ be the set of vertices of $H$ mixed on $U_i$. Since $|W_i|>|H|-\varepsilon n\ge|H|/2$ for every $i\in I$ and $|I|\le s\le k\le|H|$, applying \cref{lem:prescribed-selection} to $H$ and $\{W_i:i\in I\}$ with $\gamma=1/2$ and $c=1$ yields a set $D\subseteq V(H)$ with $|D|\le|H|/2$ and $|D\cap W_i|\ge\alpha|H|$ for each $i\in I$ such that $|S\setminus D|\ge k-1$ for every minimal separator $S$ of $H$. Because $\sum_{i\in I}\ell_i\le s\varepsilon n<\alpha|H|$, we may greedily choose pairwise disjoint subsets $Z_i\subseteq D\cap W_i$ with $|Z_i|=\ell_i$ for all $i\in I$. For each $i\in I$, every vertex of $Z_i$ is mixed on $U_i$, so $T[U_i\cup Z_i]$ is a strongly connected tournament of order $n_i$. Replace each such $U_i$ by $U_i\cup Z_i$, so that it is now finished, and set $H'=H-\bigcup_{i\in I}Z_i$. Since $\bigcup_{i\in I}Z_i\subseteq D$, we have $|H'|\ge|H-D|\ge|H|/2\ge2^{-2k-1}n>k-1$, so \cref{prop:connectivity} implies that $H'$ is strongly $(k-1)$-connected.

Let $k'$ be the number of remaining cycle lengths, namely $\ell_i>\varepsilon n\ge3$ for each unfinished set $U_i$ and $n_i\ge3$ for each $s<i\le k$. Since $|H'|\ge2^{-2k-1}n>0$ and $|H'|$ equals the sum of these $k'$ lengths, we have $1\le k'\le k$. Moreover, $H'$ is strongly $k'$-connected. Indeed, if $I=\emptyset$, then $H'=H$ is strongly $k$-connected. If $I\ne\emptyset$, then $H'$ is strongly $(k-1)$-connected and at least $|I|\ge1$ of the sets $U_1,\ldots,U_s$ are finished, so $k'\le k-1$. Applying \cref{thm:main} to $H'$ yields a cycle factor of $H'$ consisting of a cycle $C_i'$ of length $\ell_i$ for each unfinished set $U_i$ and a cycle $C_i$ of length $n_i$ for each $s<i\le k$. For each unfinished set $U_i$, since $\ell_i>\varepsilon n$ and fewer than $\varepsilon n$ vertices of $H'$ are not mixed on $U_i$, the cycle $C_i'$ contains a vertex mixed on $U_i$. Hence $T[U_i\cup V(C_i')]$ is a strongly connected tournament of order $n_i$, so by \cref{mo} it contains a Hamilton cycle $C_i$. Similarly, for each finished set $U_i$, the tournament $T[U_i]$ contains a Hamilton cycle $C_i$ by \cref{mo}. Since $v_i\in U_i\subseteq V(C_i)$ for every $i\in[s]$, the cycles $C_1,\ldots,C_k$ form the desired cycle factor.
\end{proof}

\bigskip
\noindent \textbf{Declaration of AI.}
We used ChatGPT 6.2 Sol as a research tool. On November 24, 2026,
when presented with \cref{conj:song}, it generated a complete proof
of the conjecture. After carefully verifying every step of the
argument, we independently reorganized and rewrote the proof
through several rounds of revision to improve its clarity and
readability, resulting in the proof presented in this paper.
The conjecture stated at the end of this paper originated from
an idea proposed by the authors, which ChatGPT subsequently
developed into a precise mathematical formulation.
The authors take full responsibility for the correctness and
content of this paper. A Lean~4 formalization of
\cref{thm:main,thm:prescribed-vertices} is available at
\url{https://github.com/ZhilanWang/Song-Cycle-Factor-Conjecture}.

\setlength{\bibsep}{1pt plus 0.5pt minus 1pt}

\end{document}